\documentclass[pdflatex,sn-mathphys-num]{sn-jnl}

\usepackage{amsmath,amssymb,amsfonts}
\usepackage{amsthm}%

\usepackage{mathrsfs}%
\usepackage[title]{appendix}

  \usepackage{textcomp}
\usepackage{manyfoot}
\usepackage{booktabs}

   \usepackage{enumitem}
  \usepackage{geometry}

\usepackage{color, soul}
\usepackage[all]{xy}
\usepackage{tikz-cd}

\def\Ae{\text{\AE}}

\def\op{\textrm{op}}

\def\Lip{{\textrm Lip}}
\def\ult{\mathcal U}
\def\A{\mathcal A}
\def\B{\mathcal B}

\def\I{\mathcal I}
\def\L{\mathcal L}
\def\J{\mathcal J}

\def\PI{\mathcal{PI}}

\def\max{{\textrm max}}
\def\reg{{\textrm reg}}
\def\inj{\textrm inj}
\def\Linj{\textrm Linj}

\def\op{\textrm op}

\newtheorem{theorem}{Theorem}[section]

\newtheorem{prop}[theorem]{Proposition}
\newtheorem{corollary}[theorem]{Corollary}
\theoremstyle{definition}

\newtheorem{definition}[theorem]{Definition}

\newtheorem{example}[theorem]{Example}

\numberwithin{equation}{section}

\begin{document}



\title[Observations about injective hulls of Lipschitz operator ideals]{Observations about injective hulls of Lipschitz operator ideals}

\author{Nahuel Albarrac\'{\i}n}

\affil{\orgdiv{Departamento de Matem\'aticas}, \orgname{Facultad de Ciencias Exactas y Naturales, Universidad de Buenos Aires}, \orgaddress{\street{Av. Int. Güiraldes 2160}, \city{Buenos Aires}, \postcode{C1428}, \country{Argentina}}}

\abstract{We continue the study of two procedures over a Lipschitz operator ideal $\I$, called the injective hull $\I^{\inj}$ and the Lipschitz-injective hull $\I^{\Linj}$. We begin by revisiting some few results, and then we explore these procedures when applied to the Lipschitz operator ideal generated by a factorization ideal of linear operators, showing how to capture some concepts of the nonlinear geometry of Banach spaces, such as Lipschitz retracts and Lipschitz embeddings, under the framework of Lipschitz ideals. Examples of proper Lipschitz operator ideals whose Lipschitz-injective hull contains the identity operator of every separable Banach space are exhibited. As a consequence, it is shown that there is a Lipschitz operator ideal $\I$ such that $\I^{\inj}$ and $\I^{\Linj}$ do not have the same linear operators. These procedures are also studied in relation to the maximal hull $\I^{\max}$ of a Lipschitz operator ideal $\I$, and it is proved that $(\I^{\max})^{\inj}=(\I^{\inj})^{\max}$ and $(\I^{\Linj})^{\max}=(\I^{\max})^{\Linj}$, in other words, the two injective hull procedures commute with the maximal hull procedure.}

\maketitle

\section{Introduction}

Given a Banach ideal of linear operators $\A$, there are two equivalent ways to define its injective hull $\A^{\inj}$. For a bounded linear operator $T\colon E\rightarrow F$ between Banach spaces, these are the following.

\begin{enumerate}
\item $T\in \A^{\inj}(E, F)$ if and only if $J_{F}\circ T\in \A(E,\ell_{\infty}(B_{F'}))$, where $F'$ is the dual of $F$ and $J_{F}\colon F\rightarrow \ell_{\infty}(B_{F'})$ is the canonical linear isometry.
\item $T\in \A^{\inj}(E,F)$ if and only if there exists an operator $R\in \A(E,\cdot)$ that \textit{dominates $T$} in the sense that $\|Tv\|\leq \|Rv\|$ for every $v\in E$.
\end{enumerate}
In this case,
$$
\|T\|_{\A^{\inj}}=\|J_{F}\circ T\|_{\A}=\inf \{\|R\|_{\A}: R\text{ dominates }T\}.
$$ The proof of the equivalence between (1) and (2) can be found in \cite[Proposition~8.4.4]{Pie}. In this work, for a Lipschitz operator ideal $\I$, we continue the study of its \textit{injective hull} $\I^{\inj}$ introduced by Achour, Rueda, S\'anchez-P\'erez and Yahi \cite[Definition 2.2]{ARSPY}, and the (Banach-valued version of its) \textit{Lipschitz-injective hull} $\I^{\Linj}$ introduced by Achour, Dahia and Turco \cite{AchDaTur}. Thanks to the aforementioned paper, it is known that $\I^{\inj}\subseteq \I^{\Linj}$, and some examples in which the inclusion is strict are presented in it (one of them will be revisited here). We will prove that, moreover, there exists a Lipschitz operator ideal $\I$ such that the \textit{linear operators} belonging to $\I^{\inj}$ are not the same as those belonging to $\I^{\Linj}$.

The paper is organized as follows. In Section \ref{section notation} we present notation, definitions and preliminary results. In Section \ref{section several properties} we revisit some results and examples on injective hull procedures. In Section \ref{factorization ideals}, we explore injective hull procedures when applied to certain factorizations ideals. In Section \ref{section maximal} we study injective hull procedures in connection with the maximal hull procedure of a Lipschitz ideal.

\section{Notation, definitions and preliminary results}
\label{section notation}

Throughout this paper, $E, F, G$ will denote Banach spaces over $\mathbb{R}$, and $X, Y, Z$ pointed metric spaces (hereafter, \textit{metric spaces}). The base point of a metric space will be denoted by $0$. Given a Banach space $E$, we denote by $B_{E}$ its closed unit ball, by $E'$ its dual space, and by $k_{E}\colon E\rightarrow E''$, $J_{E}\colon E\rightarrow \ell_{\infty}(B_{E'})$ the canonical embeddings. We shall use $f, g, h$ for Lipschitz functions and $R, S, T$ for linear operators. Given Banach spaces $E, F$ and a metric space $X$, $\L(E,F)$ denotes the space of bounded linear operators from $E$ to $F$ endowed with the usual operator norm, and $\Lip_{0}(X,E)$ denotes the space of Lipschitz functions $f\colon X\rightarrow E$ such that $f(0)=0$, endowed with the Lipschitz norm
$$
\Lip(f):=\sup\limits_{x,y\in X, x\neq y}\frac{d(f(x), f(y))}{d(x,y)}.
$$
The elements of $\Lip_{0}(X,E)$ are called \textit{Lipschitz operators}. In the scalar-valued case, we write $X^{\#}=\Lip_{0}(X,\mathbb{R})$ and call it the \textit{Lipschitz dual} of $X$. The Lipschitz dual of $X$ has a predual called \textit{Lipschitz-free space} or \textit{Arens-Eells space} \cite[Theorem 3.3]{Weaver}, which can be defined as follows: denote by $\delta_{X}\colon X\rightarrow (X^{\#})'$ the metric isometry given by $\delta_{X}(x)(f)=f(x)$ for $f\in X^{\#}$. The Arens--Eells space of $X$, here denoted by $\Ae(X)$, is the closed linear span of the image of $\delta_{X}$, in other words,
$$
\Ae(X):=\overline{\text{span}\left\{\delta_{X}(x): x\in X\right\}}
$$

For $x\in X$, we will write $\delta_{x}$ instead of $\delta_{X}(x)$. The space $\Ae(X)$ has the following universal property \cite[Theorem 3.6]{Weaver}: for every Banach space $E$ and $f\in \Lip_{0}(X,E)$, there exists a unique linear operator $L_{f}\colon\Ae (X)\longrightarrow E$ such that $L_{f}\circ \delta_{X}=f$ and $\|L_{f}\|=\Lip(f)$, as illustrated in the diagram below,
\begin{center}
\begin{tikzcd}[column sep= 2 cm, row sep= 1 cm]
& X\arrow[r, "f"]\arrow[hook]{d}[swap]{\delta_{X}} & E\\
&\Ae (X)\arrow{ur}[swap]{L_{f}} &
\end{tikzcd}
\end{center}
We will refer to the operator $L_{f}$ as \textit{the linearization of $f$}. 

For any Banach space $E$, there is a quotient operator $\beta_{E}\colon \Ae(E)\rightarrow E$ such that $\beta_{E}\circ \delta_{E}=Id_{E}$ \cite[Lemma 2.4]{GK}, which is known as the \textit{baricenter map}. In particular, the linearization of $Id_{E}$ is $\beta_{E}$.

A subclass $\I$ of $\Lip_{0}$ is said to be a Lipschitz operator ideal if it satisfies:
\begin{enumerate}
\item $\I(X,E)$ is a linear subspace of $\Lip_{0}(X,E)$,
\item For every function $g \in X^\#$ and every $v\in E$, the function $x\mapsto g(x) v$ belongs to $\I(X,E)$,
\item (Ideal property) If $f\in \I(X,E)$, $R\in \L(E,F)$ and $g \in \Lip_0(Y,X)$, then $R\circ f\circ g \in \I(Y,F)$.
\end{enumerate}

A Lipschitz ideal $\I$, together with a function $\|\cdot\|_{\I}\colon \I\rightarrow \mathbb [0,+\infty)$ such that
\begin{enumerate}
\item  $(\I(X,E), \|\cdot\|_{\I})$ is a Banach space,
\item For every function $f \in X^\#$ and every $v\in E$, $\|f(\cdot)v\|_{\I}=\Lip(f)\|v\|$,
\item If $f\in \I(X,E)$, $R\in \L(E,F)$ and $g \in \Lip_0(Y,X)$, then
\[
\|R\circ f\circ g\|_{\I}\leq \|R\| \|f\|_{\I} \Lip(g),
\]
\end{enumerate}
is called a Banach Lipschitz operator ideal (hereafter, \textit{Banach Lipschitz ideal}). This definition was introduced by Achour, Rueda, S\'anchez-P\'erez and Yahi \cite{ARSPY}, and independently by Cabrera-Padilla, Ch\'avez-Dom\'{\i}nguez, Jim\'enez-Vargas and Villegas-Vallecillos \cite{CPCDJVVV} under the name of \textit{generic Lipschitz ideal}. We shall use $\I$, $\J$ to denote Banach Lipschitz ideals, and $\A$, $\B$ for Banach ideals of linear operators (hereafter, \textit{Banach ideals}). Given $1\leq p<\infty$, we denote by $\Pi_{p}$ the Banach ideal of $p$-summing operators, and by $\mathcal{PI}_{p}$ the ideal of Pietsch $p$-integral operators, which satisfies $\PI_{p}^{\inj}=\Pi_{p}$.

As in the case of Banach ideals, if $\I, \J$ are Banach Lipschitz ideals, we write $\I\subseteq \J$ if for every metric space $X$, Banach space $E$, and every $f\in \I(X,E)$, one has $f\in \J(X,E)$ with $\|f\|_{\J}\leq \|f\|_{\I}$. In particular, $\I\subseteq \Lip_{0}$ for every Banach Lipschitz ideal $\I$.

If $\I$ is a Banach Lipschitz ideal, it follows from its definition (and from the definition of Banach ideal) that $\I\cap \L$, the class of linear operators belonging to $\I$, is a Banach ideal.

If $\mathfrak{U}_{1}$ and $\mathfrak{U}_{2}$ are two ideals, each of which is either linear or Banach Lipschitz, we denote by $\mathfrak{U}_{1}\circ \mathfrak{U}_{2}$ the class of operators $\phi$ admitting a factorization $\phi=\phi_{1}\circ \phi_{2}$, with $\phi_{1}\in\mathfrak{U}_{1}$ and $\phi_{2}\in \mathfrak{U}_{2}$. The quasi-norm of $\phi$ in $\mathfrak{U}_{1}\circ \mathfrak{U}_{2}$ is defined by
\[
\|\phi\|_{\mathfrak{U}_{1}\circ \mathfrak{U}_{2}}
:=\inf \{\|\phi_{1}\|_{\mathfrak{U}_{1}} \|\phi_{2}\|_{\mathfrak{U}_{2}}\},
\]
where the infimum is taken over all possible factorizations. The composition $\mathfrak{U}_{1}\circ \mathfrak{U}_{2}\circ \mathfrak{U}_{3}$ is defined as $\mathfrak{U}_{1}\circ (\mathfrak{U}_{2}\circ \mathfrak{U}_{3})$, or equivalently as $(\mathfrak{U}_{1}\circ \mathfrak{U}_{2})\circ \mathfrak{U}_{3}$. As an example, note that if $\I$ is a normed Lipschitz ideal, the ideal property of $\I$ can be written as
\[
\L\circ \I\circ \Lip_{0}\subseteq \I.
\]

As pointed out in \cite[Page 256]{AlTur}, for any Banach Lipschitz ideal $\I$, the quasi-norm of the composition $\Lip_{0}\circ \I$ is a norm, so that $\Lip_{0}\circ \I$ is a Banach Lipschitz ideal. Following \cite[Definition 6.1]{CPCDJVVV}, a Banach Lipschitz ideal $\I$ is said to have the \textit{strong ideal property} if $\Lip_{0}\circ \I=\I$. That is, given a metric space $X$, Banach spaces $E$ and $F$, $f\in \I(X,E)$ and $g\in \Lip_{0}(E,F)$, one has $g\circ f\in \I(X,F)$ and
\[
\|g\circ f\|_{\I}\leq \Lip(g)\|f\|_{\I}.
\]

We mention two procedures to generate Lipschitz ideals from a Banach ideal $\A$: these are the \textit{composition ideal} $\A\circ \Lip_{0}$, introduced by Achour, Rueda, S\'anchez-P\'erez and Yahi \cite{ARSPY} and also studied by Saadi \cite{Saa}, Turco and Villafañe \cite{TV}, and the ideal $\Lip_{0}\circ \A\circ \Lip_{0}$ studied in \cite{AlTur}, which has the strong ideal property.

For a metric space $X$ and a Banach space $E$, $\A\circ \Lip_{0}(X,E)$ consists of the Lipschitz functions $f\colon X\rightarrow E$ such that there exist a Banach space $G$ and operators $g\in \Lip_{0}(X,G)$, $T\in \A(G,E)$ such that $f=T\circ g$,
\begin{center}
\begin{tikzcd}[column sep= 1.5 cm, row sep= 1 cm]
X\arrow["f", rr] \arrow{rd}[swap]{g} & & E\\
 & G\arrow{ur}[swap]{T} & 
\end{tikzcd}
\end{center}
with norm
\[
\|f\|_{\A\circ \Lip_{0}}=\inf \{\|T\|\Lip(g)\},
\]
where the infimum is taken over such factorizations of $f$. By \cite[Proposition 3.2]{ARSPY}, a Lipschitz operator $f\in \Lip_{0}(X,E)$ belongs to $\A\circ \Lip_{0}(X,E)$ if and only if the linearization $L_{f}$ belongs to $\A(\Ae(X), E)$, and in such case, $\|f\|_{\A\circ \Lip_{0}}=\|L_{f}\|_{\A}$.

Similarly, $\Lip_{0}\circ \A\circ \Lip_{0}(X,E)$ consists of the Lipschitz functions $f\colon X\rightarrow E$ such that there exist Banach spaces $G_{1}$ and $G_{2}$ and operators $g_{1}\in \Lip_{0}(X,G_{1})$, $g_{2}\in \Lip_{0}(G_{2},E)$, $T\in \A(G_{1},G_{2})$ such that $f=g_{2}\circ T\circ g_{1}$,
\begin{equation*}
\begin{tikzcd}[column sep= 3 cm, row sep= 1 cm]
X\arrow["f", r]\arrow{d}[swap]{g_1} & E\\
G_{1}\arrow{r}[swap]{T} &\arrow{u}[swap]{g_{2}} G_{2}
\end{tikzcd}
\end{equation*}
with norm
\begin{align*}
\|f\|_{\Lip_{0}\circ\A\circ\Lip_{0}}
=\inf\{\Lip(g_{2})\|T\|_{\A}\Lip(g_{1})\},
\end{align*}
where the infimum is taken over such factorizations of $f$.

Given a Banach Lipschitz ideal $\I$, Achour, Rueda, S\'anchez-P\'erez and Yahi \cite[Definition 2.2]{ARSPY} introduce its \textit{injective hull} $\I^{\inj}$. Given a metric space $X$ and a Banach space $E$, $\I^{\inj}(X,E)$ consists of the functions $f\in \Lip_{0}(X,E)$ such that $J_{E}\circ f\in \I(X,\ell_{\infty}(B_{E'}))$, and for such an $f$, one defines
\[
\|f\|_{\I^{\inj}}=\|J_{E}\circ f\|_{\I}.
\]
The ideal $\I$ is said to be injective if $\I^{\inj}=\I$. In the definition of the injective hull of $\I$, as in the linear case, one may take any linear isometry $j$ from $E$ into a $1$-injective Banach space $F$ instead of the isometry $J_{E}$.

Similarly, one defines the \textit{regular hull} $\I^{\reg}$. Given a metric space $X$ and a Banach space $E$, $\I^{\reg}(X,E)$ consists of the functions $f\in \Lip_{0}(X,E)$ such that $k_{E}\circ f\in \I(X,E'')$, and for such an $f$, one defines
\[
\|f\|_{\I^{\reg}}=\|k_{E}\circ f\|_{\I}.
\]
The ideal $\I$ is said to be \textit{regular} if $\I^{\reg}=\I$.

For every Banach Lipschitz ideal $\I$, as in the case of Banach ideals, one has
\[
\I^{\reg}\subseteq \I^{\inj},
\]
and in particular, every injective Banach Lipschitz ideal is regular. 

It's immediate from the definition of injective and regular hulls that
\begin{align}
\label{eq: injective hull of lip ideal intersected with linear operators}
(\I\cap \L)^{\inj} &=\I^{\inj}\cap \L
\\
(\I\cap \L)^{\reg} &=\I^{\reg}\cap \L
\end{align}
for any Banach Lipschitz ideal $\I$.

Given a Banach ideal $\A$, by \cite[Proposition 2.4]{AchDaTur} and its proof, applying the regular and injective hulls procedures to the Lipschitz ideal $\A\circ \Lip_{0}$ gives
\begin{align}
\label{eq: regular hull of composition ideal}
(\A\circ \Lip_{0})^{\reg}=\A^{\reg}\circ \Lip_{0}\\
\label{eq: injective hull of composition ideal}
(\A\circ \Lip_{0})^{\inj}=\A^{\inj}\circ \Lip_{0}
\end{align}
The following definition was introduced by Achour, Dahia and Turco \cite{AchDaTur} for classes of Lipschitz functions between metric spaces, but here we consider its adaptation for Banach-valued Lipschitz operators following \cite[Definition 3.2]{Sal}. In what follows, given $f\in \Lip_{0}(X, E)$ and $g\in \Lip_{0}(X, F)$, we say that \textit{$g$ dominates $f$} if
\[
\|f(x)-f(y)\|\leq \|g(x)-g(y)\|
\]
for all $x,y\in X$.

\begin{definition}
Given a Banach Lipschitz ideal $\I$, its \textit{Lipschitz-injective hull} $\I^{\Linj}$ consists of the Lipschitz operators $f\in \Lip_{0}(X,E)$ such that there exist a Banach space $F$ and $g\in \I(X,F)$ such that $g$ dominates $f$, and in this case,
\[
\|f\|_{\I^{\Linj}}:=\inf \{\|g\|_{\I}\},
\]
where the infimum is taken over all $g$ in $\I$ dominating $f$. The ideal $\I$ is said to be \textit{Lipschitz-injective} if $\I^{\Linj}=\I$.
\end{definition}

For any Banach Lipschitz ideal $\I$, we have that $\I^{\Linj}$ is a Banach Lipschitz ideal thanks to \cite[Proposition 3.3]{Sal}.

\section{Injective hulls: revisiting some results and examples}
\label{section several properties}
Let $\I$ be a Banach Lipschitz ideal, and $f\in \Lip_{0}(X,E)$. The characterization of $\I^{\inj}$ due to Yahi, Achour and Dahia \cite[Theorem 3]{YAD} tells us that $f\in \I^{\inj}(X,E)$ if and only if there exist a Banach space $G$ and a Lipschitz operator $g\in \I(X,G)$ such that for all finite sequence $(x_{i}, y_{i}, a_{i})_{i=1}^{n}\subseteq X\times X\times \mathbb{R}$,

\begin{align}
\label{eq: injective hull domination condition}
\left\|\sum_{i=1}^{n}a_{i}\left(f(x_{i})-f(y_{i})\right)\right\|\leq \left\|\sum_{i=1}^{n}a_{i}\left (g(x_{i})-g(y_{i})\right)\right\|
\end{align}
 and in such a case, $\|f\|_{\I^{\inj}}=\inf \{\|g\|_{\I}\}$, where the infimum is taken over all such $g$. This characterization gives the following preliminary result, which can be compared with the linear case found in the book of Pietsch \cite[Theorem 4.6.9]{Pie}, or alternatively, \cite[Theorem 13]{AchDa}.

\begin{prop}
\label{prop: injectivity characterization in terms of linear isometries}
Let $\I$ be a Banach Lipschitz ideal.
\begin{enumerate}
\item[a)] Let $X$ be a metric space, $E$ a Banach space, $f\in \Lip_{0}(X,E)$, and $j\colon E\rightarrow F$ a linear isometry from $E$ into a Banach space $F$. If $j\circ f\in \I(X,F)$, then $f\in \I^{\inj}(X,E)$ with $\|f\|_{\I^{\inj}}\leq \|j\circ f\|_{\I}$.
\item[b)] The ideal $\I$ is injective if and only if whenever $X$ is a metric space, $E$ is a Banach space, $f\in \Lip_{0}(X,E)$, and $j\colon E\rightarrow F$ is a linear isometry such that $j\circ f\in \I(X,F)$, then $f\in \I(X,E)$ with $\|f\|_{\I}=\|j\circ f\|_{\I}$.
\end{enumerate}
\end{prop}

\begin{proof}[Proof]\hfill
\begin{enumerate}
\item[a)] Since $j\colon E\rightarrow F$ is a linear isometry, we see that condition \eqref{eq: injective hull domination condition} is satisfied for $f$ by taking $g=j\circ f$ (and moreover, we have an equality), so the desired conclusion follows.
\item[b)] If $\I=\I^{\inj}$, taking $f$ and $j$ as in the statement, by item (a) we have $f\in \I(X,E)$ with $\|f\|_{\I}\leq \|j\circ f\|_{\I}\leq \|f\|_\I$. For the converse implication, it suffices to take the linear isometry $J_{E}$.
\end{enumerate}
\end{proof}

A Banach space $E$ is said to be \textit{Lipschitz 1-injective} whenever, given a metric subspace $X$ of a metric space $Y$ containing the base point of $Y$ and a function $f\in \Lip_{0}(X,E)$, there exists $\widetilde{f}\in \Lip_{0}(Y,E)$ extending $f$ such that $\Lip(\widetilde{f})=\Lip(f)$. Thanks to McShane's extension theorem, it can be shown that $\ell_{\infty}(\Gamma)$ is Lipschitz 1-injective for every index set $\Gamma$. The following characterization of the Lipschitz injective hull, based on \cite[Proposition 1.2]{AchDaTur}, will be useful.

\begin{prop}
\label{prop: lipschitz injective hull in terms of embedding into lip 1-injective space}
Let $\I$ be a Banach Lipschitz ideal, $X$ a metric space, $E$ a Banach space, $j\colon E\rightarrow F$ an isometry (not necessarily linear) from $E$ into a Lipschitz $1$-injective Banach space $F$ such that $j(0)=0$, and let $f\in \Lip_{0}(X,E)$. Then $f\in \I^{\Linj}(X,E)$ if and only if $j\circ f\in  \Lip_{0}\circ \I(X,F)$, and in this case, $\|f\|_{\I^{\Linj}}=\|j\circ f\|_{\Lip_{0}\circ \I}$.
\end{prop}

\begin{proof}[Proof]
Suppose that $f\in \I^{\Linj}(X,E)$, and let $G$ be a Banach space and $g\in \I(X,G)$ such that $g$ dominates $f$. Since $j$ is an isometry, $g$ also dominates $j\circ f$ and, therefore, the function $h\colon g(X)\subset G \rightarrow F$ given by $h(y)=j\circ f(x)$ whenever $y=g(x)$ is well defined, $h\in \Lip_0(g(X), F)$, and $\Lip(h)\leq 1$. Since $F$ is  Lipschitz  $1$-injective, there exists $\widetilde{h}\colon G\rightarrow F$ extending $h$ such that $\Lip(\widetilde{h})=\Lip(h)$. Thus, we have $j\circ f= \widetilde{h}\circ g$, so that $j\circ f\in \Lip_{0}\circ \I(X,F)$ and $\|j\circ f\|_{\Lip_{0}\circ \I}\leq \|g\|_{\I}$. Taking the infimum over the norms of the functions $g$ that dominate $f$, we obtain $\|j\circ f\|_{\Lip_{0}\circ \I}\leq \|f\|_{\I^{\Linj}}$.

Conversely, suppose that $j\circ f\in \Lip_{0}\circ \I(X,F)$ and let $G$ be a Banach space, $g\in \I(X,G)$, and $h\in \Lip_{0}(G,F)$ such that $j\circ f=h\circ g$. Given $x,y\in X$, we have
\begin{align*}
\|f(x)-f(y)\| &=\|j\circ f(x)-j\circ f(y)\|\leq \Lip(h)\|g(x)-g(y)\|
\\
&=\|(\Lip(h)g)(x)- (\Lip(h)g)(y)\|.
\end{align*}
It follows that $f\in \I^{\Linj}(X,E)$ and $\|f\|_{\I^{\Linj}}\leq \Lip(h)\|g\|_{\I}$. 
\end{proof}

Now, we will state some basic properties.

\begin{prop}
\label{prop: several properties of lip inj}
Let $\I$ be a Banach Lipschitz ideal. Then
\begin{enumerate}
\item[a)]  The ideal $\I^{\Linj}$ has the strong ideal property.
\item[b)] $(\Lip_{0}\circ \I)^{\Linj}=\I^{\Linj}$.
\item[c)] $(\I^{\inj})^{\Linj}=\I^{\Linj}$.
\item[d)] $\I^{\Linj}=(\Lip_{0}\circ \I)^{\inj}$. In particular, if $\I$ has the strong ideal property, then $\I^{\Linj}=\I^{\inj}$.
\end{enumerate}
\end{prop}

\begin{proof}[Proof]
Fix a metric space $X$ and a Banach space $E$.
\begin{enumerate}
\item[a)] Let $f\in \I^{\Linj}(X,E)$ and $g\in \Lip_{0}(E, F)$. Let $G$ be a Banach space and $h\in \I(X, G)$ such that $h$ dominates $f$. Given $x,y\in X$, we have
$$
\|g\circ f(x)-g\circ f(y)\|\leq \|(\Lip(g)h)(x)-(\Lip(g)h)(y)\|.
$$
Hence $g\circ f\in \I^{\Linj}(X,F)$ and $\|g\circ f\|_{\I^{\Linj}}\leq \Lip(g)\|h\|_{\I}$. Taking the infimum over the norms of the functions $h$ in $\I(X,\cdot)$ that dominate $f$, it follows that $\|g\circ f\|_{\I^{\Linj}}\leq \Lip(g)\|f\|_{\I^{\Linj}}$.
\item[b)] Since $\I\subseteq \Lip_{0}\circ \I$, it follows that $\I^{\Linj}\subseteq (\Lip_{0}\circ \I)^{\Linj}$. To prove the reverse inclusion, let us take $f\in (\Lip_{0}\circ \I)^{\Linj}(X, E)$ and let $G$ be a Banach space and $g\in \Lip_{0}\circ \I(X,G)$ such that $g$ dominates $f$. Let $F$ be a Banach space, $g_{2}\in \I(X,F)$, and $g_{1}\in \Lip_{0}(F,G)$ such that $g=g_{1}\circ g_{2}$. Given $x,y\in X$, we have
\begin{align*}
\|f(x)-f(y)\| &\leq \|g(x)-g(y)\|\leq \Lip(g_1) \|g_2(x)-g_2(y)\|
\\
&=\|(\Lip(g_{1})g_{2})(x)-(\Lip(g_{1})g_{2})(y)\|.
\end{align*}
Consequently, $f\in \I^{\Linj}(X,E)$ with $\|f\|_{\I^{\Linj}}\leq \Lip(g_{1})\|g_{2}\|_{\I}$. Since this inequality does not depend on the factorization of $g$, we have $\|f\|_{\I^{\Linj}}\leq \|g\|_{\Lip_0 \circ \I}$. Taking the infimum over the norms of the functions $g$ in $\Lip_{0}\circ \I$ that dominate $f$, we obtain $\|f\|_{\I^{\Linj}}\leq \|f\|_{(\Lip_{0}\circ \I)^{\Linj}}$.

\item[c)] Since $\I\subseteq \I^{\inj}$, we have $\I^{\Linj}\subseteq (\I^{\inj})^{\Linj}$. Now, let us take $f\in (\I^{\inj})^{\Linj}(X, E)$ and let $G$ be a Banach space and $g\in \I^{\inj}(X,G)$ such that $g$ dominates $f$. Then, $J_{G}\circ g\in \I(X,\ell_{\infty}(B_{G'}))$ dominates $f$ because $J_G$ is an isometry. It follows that $f\in \I^{\Linj}(X, E)$ and $\|f\|_{\I^{\Linj}}\leq \|J_{G}\circ g\|_{\I}=\|g\|_{\I^{\inj}}$. Taking the infimum over the norms of the functions $g$ in $\I^{\inj}$ that dominate $f$, we obtain that $\|f\|_{\I^{\Linj}}\leq \|f\|_{(\I^{\inj})^{\Linj}}$.

\item[d)] By Proposition \ref{prop: lipschitz injective hull in terms of embedding into lip 1-injective space}, a Lipschitz operator $f\in \I^{\Linj}(X,E)$ if and only if $J_E \circ f\in \Lip_0 \circ \I(X,\ell_{\infty}(B_{E'}))$ or, equivalently, $f\in (\Lip_0 \circ \I)^{\inj}(X,E)$. From the same equivalences it follows the equality of the norms.
\end{enumerate}
\end{proof}

Combining item (d) of Proposition \ref{prop: several properties of lip inj} with equation \eqref{eq: injective hull of lip ideal intersected with linear operators}, we get
\begin{corollary}
\label{coro: injective hulls intersected with L}
Let $\I$ be a Banach Lipschitz ideal.  Then
$$\I^{\Linj}\cap \L=((\Lip_{0}\circ \I)\cap \L)^{\inj}.$$
\end{corollary}

Analogously to item (b) of Proposition \ref{prop: injectivity characterization in terms of linear isometries}, we have the following characterization.

\begin{prop}
\label{prop: lipschitz injective hull in terms of metric isometries}
Let $\I$ be a Banach Lipschitz ideal with the strong ideal property. Then $\I=\I^{\Linj}$ if and only if whenever $X$ is a metric space, $E$ is a Banach space, $f\in \Lip_{0}(X,E)$, and $j\colon E\rightarrow F$ is an isometry (not necessarily linear) such that $j\circ f\in \I(X,F)$, then $f\in \I(X,E)$ with $\|f\|_{\I}=\|j\circ f\|_{\I}$.
\end{prop}

\begin{proof}[Proof]
Fix a metric space $X$, a Banach space $E$, and suppose that $\I=\I^{\Linj}$. Let us take $f$ and $j$ as in the statement. Since $j\circ f\in \I(X,F)$ dominates $f$ because $j$ is an isometry, we have $f\in \I^{\Linj}(X,E)=\I(X,E)$ with $\|f\|_{\I}\leq \|j\circ f\|_{\I}$, and the reverse inequality follows from the ideal property.

Conversely, let us take $f\in \Lip_{0}(X,E)$. If $f\in \I^{\Linj}(X,E)$, by Proposition \ref{prop: lipschitz injective hull in terms of embedding into lip 1-injective space} we have $J_{E}\circ f\in \Lip_0\circ \I(X,\ell_{\infty}(B_{E'}))=\I(X,\ell_{\infty}(B_{E'}))$ with $\|f\|_{\I^{\Linj}}=\|J_{E}\circ f\|_{\I}$. By hypothesis, this implies that $f\in \I(X,E)$ with $\|f\|_{\I}=\|J_{E}\circ f\|_{\I}$. We conclude that $\I^{\Linj}\subseteq \I$. The reverse inclusion is trivial.
\end{proof}

As an example of a Lipschitz-injective ideal, we have the ideal of Lipschitz $p$-summing operators introduced by Farmer and Johnson \cite{FJ}, which we denote by $\Pi_{p}^{L}$. An operator $f\in \Lip_0(X,E)$ is said to be Lipschitz $p$-summing if there exists a positive constant $C$ such that for every finite collection $x_1,\ldots, x_n, y_1, \ldots,y_n \in X$,
$$
\sum_{j=1}^n \|f(x_j)-f(y_j)\|^p \leq C^{p}\sup_{g\in B_{X^\#}} \sum_{j=1}^n |g(x_j)-g(y_j)|^p,
$$ and the Lipschitz $p$-summing norm $\|f\|_{\Pi_{p}^{L}}$ is defined as the infimum of the constants $C$ such that the above inequality holds.
From this definition, it's immediate that $\Pi_{p}^{L}$ has the strong ideal property, and it's Lipschitz-injective in view of Proposition \ref{prop: lipschitz injective hull in terms of metric isometries}. Moreover, denoting by $\mathcal{PI}_{p}$ the Banach ideal of Pietsch $p$-integral operators, we have

\begin{example}
\label{example: lipschitz p summing operators}
For $1\leq p<\infty$,
$$\Pi_{p}^{L}=(\mathcal{PI}_p\circ \Lip_{0})^{\Linj}.$$
\end{example}

\begin{proof}[Proof]
By item (b) of Proposition  \ref{prop: several properties of lip inj}, it is enough to show that
$$
(\Lip_{0}\circ \mathcal{PI}_{p}\circ \Lip_{0})^{\Linj}=\Pi_{p}^{L}
$$ Since $\Lip\circ \mathcal{PI}_{p}\circ \Lip_{0}$ coincides with the ideal of (Banach-valued) Lipschitz Pietsch $p$-integral operators \cite[Definition 1.2]{AchDaTur}, the above equality follows from \cite[Proposition 1.3]{AchDaTur}.
\end{proof}

Since $\Pi_p=\PI_p^{\inj}$ by Pietsch's factorization theorem, we see that $(\mathcal{PI}_p \circ \Lip_0)^{\inj}= \Pi_p \circ \Lip_0$ and, in particular, it is a composition ideal. On the other hand, $\Pi_p^{L}$ is not a composition ideal \cite[Proposition 3.18]{TV}. Thus, thanks to the previous example, we can deduce that the injective hull and the Lipschitz injective hull procedures are, in general, different, as it was already shown in \cite{AchDaTur}.

In relation to the Lipschitz-injective hull of a composition ideal, we have a description in terms of a commutative diagram, which generalizes \cite[Theorem 1.1]{AchDaTur}.

\begin{prop}
\label{prop: diagram for lip inj of ideal of composition type}
Let $\mathcal{A}$ be a Banach ideal, $X$ a metric space, $E$ a Banach space, and $f\in \Lip_{0}(X,E)$. The following are equivalent:
\begin{itemize}
\item[(i)] $f\in (\A\circ \Lip_{0})^{\Linj}(X,E)$.
\item[(ii)] There exist Banach spaces $G_{1}$ and $G_{2}$, an operator $T\in \A(G_{1},G_{2})$, subsets $Y_1$ and $Y_2$ of $G_{1}$ and $G_{2}$ respectively containing $0$ and such that $T(Y_1)\subseteq Y_2$, and functions $g_{1}\in\Lip_{0}(X, Y_1)$ and  $g_{2}\in \Lip_{0}(Y_2, E)$ such that $f= g_{2}\circ T|_{Y_1}\circ g_{1}$, as illustrated in the following diagram
\end{itemize}
\begin{center}
\begin{tikzcd}[column sep= 3 cm, row sep= 1 cm]
X\arrow["f", r]\arrow{d}[swap]{g_{1}} & E\\
Y_1 \arrow{r}[swap]{T|_{Y_1}}\arrow[d, hook]& Y_2\arrow{u}[swap]{g_{2}}\arrow[d, hook]\\
G_{1}\arrow{r}[swap]{T} & G_{2}
\end{tikzcd}
\end{center}
In this case,
\begin{align*}
\|f\|_{(\A\circ \Lip_{0})^{\Linj}}= \inf \{\Lip(g_{2}) \|T\|_{\A} \Lip(g_{1})\},
\end{align*}
where the infimum is taken over all factorizations of $f$ as in the statement.
\end{prop}

\begin{proof}[Proof]
Let $C$ denote the infimum appearing in the statement.

Suppose that $f\in (\A\circ \Lip_{0})^{\Linj}(X,E)$. Then there exist a Banach space $G_2$ and a function $h\in \A\circ \Lip_{0}(X,G_2)$ such that $h$ dominates $f$. Take a factorization of $h$ through a Banach space $G_1$ of the form $h=T\circ g$, with $g\in \Lip_{0}(X,G_1)$ and $T\in \A(G_1,G_2)$. Since $h$ dominates $f$, the function $g_{2}\colon h(X)\rightarrow E$, given by $g_{2}(h(x))=f(x)$ for $x\in X$, is well defined and satisfies $\Lip(g_{2})\leq 1$. Setting $Y_{1}:=g(X)\subseteq G_1$, $Y_{2}:=h(X)\subseteq G_2$, and letting $g_{1}\colon X\rightarrow Y_{1}$ be the function defined by $g_{1}(x):=g(x)$ for $x\in X$, we obtain the factorization $f=g_{2}\circ T|_{Y_{1}}\circ g_{1}$, and therefore $C\leq \Lip(g)\|T\|_{\A}$. Since the $\A\circ \Lip_{0}$-factorization of $h$ was arbitrary, it follows that $C\leq \|h\|_{\A\circ \Lip_{0}}$, and since $h$ was any function in $\A\circ \Lip_0$ dominating $f$, we conclude that $C\leq \|f\|_{(\A\circ \Lip_{0})^{\Linj}}$.

Conversely, suppose that $f$ satisfies condition {\textit (ii)}. Consider $J_{E}\circ f=J_{E}\circ g_{2}\circ T|_{Y_1}\circ g_{1}\in \Lip_{0}(X,\ell_{\infty}(B_{E'}))$. Since $\ell_{\infty}(B_{E'})$ is Lipschitz $1$-injective, there exists $\widetilde{g}\colon G_{2}\rightarrow \ell_{\infty}(B_{E'})$ extending $J_{E}\circ g_{2}$ and such that $\Lip(\widetilde{g})=\Lip(g_{2})$. Thus, we have $J_{E}\circ f=\widetilde{g}\circ T\circ (\iota_{Y_1}^{G_{1}}\circ g_{1})$, where $\iota_{Y_1}^{G_{1}}\colon Y_1\hookrightarrow G_{1}$ is the inclusion. Hence, it follows that $J_{E}\circ f\in \Lip_{0}\circ \A\circ \Lip_{0}(X,\ell_{\infty}(B_{E'}))$, equivalently, $f\in (\Lip_{0}\circ \A\circ \Lip_{0})^{\inj}(X,E)$, and this, by virtue of item (d) of Proposition \ref{prop: several properties of lip inj}, is equivalent to saying that $f\in (\A\circ \Lip_{0})^{\Linj}(X,E)$, with $\|f\|_{(\A\circ \Lip_{0})^{\Linj}}=\|J_{E}\circ f\|_{\Lip_{0}\circ \A\circ \Lip_{0}}\leq \Lip(g_{2})\|T\|_{\A}\Lip(g_{1})$. Consequently, we get that $\|f\|_{(\A\circ \Lip_{0})^{\Linj}}\leq C$, as desired.
\end{proof}

When we consider $\mathcal{N}_{p}$ (the Banach ideal of $p$-nuclear operators), one can see that a Lipschitz operator $f\in \Lip_{0}(X,E)$ satisfies condition (ii) of the above proposition if and only if it satisfies condition (ii) of \cite[Theorem 1.1]{AchDaTur}.  Thus, $(\mathcal{N}_{p}\circ \Lip_{0})^{\Linj}$ coincides with the ideal of (Banach-valued) Lipschitz quasi $p$-nuclear operators \cite[Definition 1.3]{AchDaTur}, so we improved \cite[Proposition 2.6 (ii)]{AchDaTur}.

\section{Injective hulls and factorizations ideals}
\label{factorization ideals}

Now we will examine the differences between the injective hull and the Lipschitz-injective hull procedures when applied to a composition Lipschitz ideal generated by a \textit{factorization} ideal of linear operators. Following the notation used by Pietsch \cite{Pie}, if $\mathsf{A}$ is a class of Banach spaces, we denote by $\text{op}(\mathsf{A})$ the operators that factor linearly through a Banach space belonging to $\mathsf{A}$, that is, for Banach spaces $E$ and $F$, $T\in \text{op}(\mathsf{A})(E,F)$ if and only if there exist $G\in \mathsf{A}$ and operators $S\in \L(E,G)$, $R\in \L(G,F)$ such that $T=R\circ S$. For $T\in \text{op}(\mathsf{A})$, we define
\begin{align*}
\|T\|_{\text{op}(\mathsf{A})}:=\inf\{\|R\|\|S\|\}
\end{align*}
where the infimum is taken over all linear factorizations $T=R\circ S$ through a space belonging to $\mathsf{A}$. Here we will only consider classes $\mathsf{A}$ such that $\text{op}(\mathsf{A})$, endowed with $\|\cdot\|_{\text{op}(\mathsf{A})}$, is a Banach ideal. For example, $\op(\{E: E\text{ is separable}\})$ is the ideal of separable operators (those whose image is separable). By the isometric version of the Davis--Figiel--Johnson--Pe{\l}czy\'nski factorization theorem \cite{DFJP}, obtained by Lima, Nygaard and Oja \cite{LNO}, it follows that $\op(\{E \colon E \ \mbox{reflexive}\})$ is the Banach ideal of weakly compact operators. We also mention that $\text{op}(c_{0})$ and $\text{op}(\ell_{p})$, with $1\leq p\leq \infty$, are Banach ideals.

\begin{prop}
\label{prop: diagrams for injective hulls of op A o Lipo}
Let $X$ be a metric space, $E$ a Banach space, and $\mathsf{A}$ a class of Banach spaces such that $\op(\mathsf{A})$ is a Banach ideal. 
\begin{enumerate}
\item[a)] A function $f\in (\op(\mathsf{A})\circ \Lip_{0})^{\inj}(X,E)$ if and only if there exist $F\in \mathsf{A}$, a closed subspace $ G\subseteq F$,  $g\in \Lip_{0}(X,G)$, and $T\in \L(G,E)$ such that $f=T\circ g$. That is, the following diagram commutes.
\begin{center}
\begin{tikzcd}[column sep= 2 cm, row sep= 1 cm]
X\arrow{rd}[swap]{g}\arrow[rr, "f"] &   &E\\
                                                     & G\arrow{ur}[swap]{T}\arrow[d, hook]   & \\
                                                     &  F  &   
\end{tikzcd}
\end{center}
In this case, $\|f\|_{(\op(\mathsf{A})\circ \Lip_{0})^{\inj}}=\inf \{\|T\| \Lip(g)\}$, where the infimum is taken over all factorizations of $f$ as in the diagram.

\item[b)] A function $f\in (\op(\mathsf{A})\circ \Lip_{0})^{\Linj}(X,E)$ if and only if there exist $F\in \mathsf{A}$, a subset $Z\subseteq F$ with $0\in Z$, and $h_{1}\in \Lip_{0}(X,Z)$, $h_{2}\in \Lip_{0}(Z,E)$ such that $f=h_{2}\circ h_{1}$.
\begin{center}
\begin{tikzcd}[column sep= 2 cm, row sep= 1 cm]
X\arrow{rd}[swap]{h_1}\arrow[rr, "f"] &   &E\\
                                                     & Z\arrow{ur}[swap]{h_{2}}\arrow[d, hook]   & \\
                                                     &  F  &   
\end{tikzcd}
\end{center}
\end{enumerate}
In this case, $\|f\|_{(\op(\mathsf{A})\circ \Lip_{0})^{\Linj}}=\inf \{\Lip(h_{2})\Lip(h_{1})\}$, where the infimum is taken over all factorizations of $f$ as in the diagram.
\end{prop}

\begin{proof}[Proof]\hfill
\begin{enumerate}
\item[a)] By equation \eqref{eq: injective hull of composition ideal}, $(\op(\mathsf{A})\circ \Lip_{0})^{\inj}=\op(\mathsf{A})^{\inj}\circ \Lip_{0}$. Thus, it suffices to use that, for an operator $S\in \L(E,F)$, $S\in \op(\mathsf{A})^{\inj}(E,F)$ if and only if $S$ factors linearly through a closed subspace of a space in $\mathsf{A}$. This follows by combining \cite[Theorem 4.6.5, Proposition 4.6.6]{Pie}.
\item[b)] Suppose that $f$ admits a factorization as in the diagram, and let $f=h_{2}\circ Id_{F}|_{Z}\circ h_{1}$ be one of such factorizations. By Proposition \ref{prop: diagram for lip inj of ideal of composition type} we have $f\in (\op(\mathsf{A})\circ \Lip_{0})^{\Linj}(X,E)$, with $\|f\|_{(\text{op}(\mathsf{A})\circ \Lip_{0})^{\Linj}}\leq \Lip(h_{2})\Lip(h_{1})$.  Since the factorization of $f$ as in the diagram was arbitrary, we also get $\|f\|_{(\text{op}(\mathsf{A})\circ \Lip_{0})^{\Linj}}\leq \inf \{\Lip(h_{2})\Lip(h_{1})\}$.

Conversely, suppose that $f\in (\op(\mathsf{A})\circ \Lip_{0})^{\Linj}(X,E)$ and denote by $C$ the infimum in (ii). Given $\delta>0$, by item (ii) of Proposition \ref{prop: diagram for lip inj of ideal of composition type}, we can take Banach spaces $G_1, G_2$, $Y_1, Y_2$ subsets of $G_1$ and $G_2$ respectively, functions $g_1\in \Lip_0(X,Y_1)$, $g_2 \in \Lip_0(Y_2,E)$, and a linear operator $T\in \text{op}(\mathsf{A})(G_1,G_2)$ such that $T(Y_1)\subseteq Y_2$, in such a way that $f=g_{2}\circ T|_{Y_{1}}\circ g_{1}$ and $\Lip(g_{2})\Lip(g_{1})\|T\|_{\op(\mathsf{A})}\leq \|f\|_{(\op(\mathsf{A})\circ \Lip_{0})^{\Linj}}+\delta$. Since $T\in \text{op}(\mathsf{A})(G_{1},G_{2})$, given $\varepsilon>0$, there exist a Banach space $F\in \mathsf{A}$ and operators $S\in \L(G_{1},F)$, $R\in \L(F,G_{2})$ such that $T=R\circ S$ and $\|R\|\|T\|\leq \|T\|_{\text{op}(\mathsf{A})}+\varepsilon$. Consequently, denoting by $Z=S(Y_1)\subseteq F$, we obtain that $T|_{Y_{1}}=(R|_Z)\circ (S|_{Y_{1}})$, and therefore $f=(g_{2}\circ R |_{Z})\circ (S|_{Y_{1}}\circ g_1)$ is a factorization of $f$ as in the diagram, with
$$
\Lip(g_{2}\circ R|_{Z})\Lip(S|_{Y_{1}}\circ g_{1})\leq \Lip(g_{2})\Lip(g_{1})\|R\|\|S\|\leq \Lip(g_{2})\Lip(g_{1})\left( \|T\|_{\op(\mathsf{A})}+\varepsilon\right)
$$
Since $\varepsilon>0$ is arbitrary, we get
$$
 \Lip(g_{2}\circ R|_{Z})\Lip(S|_{Y_{1}}\circ g_{1})\leq \Lip(g_{2})\Lip(g_{1})\|T\|_{\op(\mathsf{A})}\leq \|f\|_{(\op(\mathsf{A})\circ \Lip_{0})^{\Linj}}+\delta
$$
Since $\delta>0$ was arbitrary, we deduce that $C\leq \|f\|_{(\op(\mathsf{A})\circ \Lip_{0})^{\Linj}}$.

\end{enumerate}
\end{proof}

\begin{example}
\label{example: lipschitz p factorable of chavez dominguez}
For $1\leq p<\infty$, let $\mathsf{L}_{p}$ denote the class of $L_{p}$ spaces. The Lipschitz ideal $(\text{op}(\mathsf{L}_{p})\circ \Lip_{0})^{\Linj}$ consists of Lipschitz operators that factor through a subset of an $L_{p}$ space via Lipschitz functions. This ideal was studied by Ch\'avez-Dom\'{\i}nguez \cite{ChaDo} (see also the comments after \cite[Corollary 3.5]{ChaDo}  and \cite[Page 117]{CPCDJVVV17}).
\end{example}

Given a Banach space $E$ and a class of Banach spaces $\mathsf{A}$ such that $\op(\mathsf{A})$ is a Banach ideal, the identity operator $Id_{E}$ belongs to $\op(\mathsf{A})$ if and only if $E$ is isomorphic to a complemented subspace of some Banach space belonging to $\mathsf{A}$ (see for example \cite[Lemma 1.1]{Steph76}). We now present an analogous characterization for the case when $Id_{E}\in \Lip_{0}\circ \op(\mathsf{A})\circ \Lip_{0}(E,E)$ or $Id_{E}\in (\op(A)\circ \Lip_{0})^{\Linj}(E,E)$. Recall that for a Banach space $E$ and a subspace $F\subseteq E$, $F$ is said to be complemented in $E$ if there exists a bounded linear operator $P\colon E\rightarrow F$ such that $P(v)=v$ for every $v\in F$. Analogously, given a metric space $X$, a subset $Y$ of $X$ is said to be a \textit{Lipschitz retract} of $X$ if there exists a Lipschitz function $r\colon X\rightarrow Y$ such that $r(y)=y$ for every $y\in Y$.

\begin{prop}
\label{prop: expressing that a banach space is Lipschitz equivalent to a subset}
Given a Banach space $E$ and a class of Banach spaces $\mathsf{A}$ such that $\op(\mathsf{A})$ is a Banach ideal, we have
\begin{enumerate}
\item[a)] $Id_{E}\in (\op(\mathsf{A})\circ \Lip_{0})^{\Linj}(E,E)$ if and only if $E$ is Lipschitz isomorphic to a subset of some Banach space belonging to $\mathsf{A}$.
\item[b)]  $Id_{E}\in \Lip_{0}\circ \op(\mathsf{A})\circ \Lip_{0}(E,E)$ if and only if $E$ is Lipschitz isomorphic to a Lipschitz retract of some Banach space belonging to $\mathsf{A}$.
\end{enumerate}
\end{prop}

\begin{proof}[Proof]\hfill
\begin{enumerate}
\item[a)] Suppose that $E$ is Lipschitz isomorphic to a subset $Y$ of a Banach space $G\in \mathsf{A}$, and let $f\colon Y\rightarrow E$ be a Lipschitz isomorphism. Making translations if necessary, we can assume that $0_{G}\in Y$ and $f(0)=0$. Since $Id_{E}= f\circ f^{-1}$, by item (b) of Proposition \ref{prop: diagrams for injective hulls of op A o Lipo}, we have $Id_{E}\in (\op(\mathsf{A})\circ \Lip_{0})^{\Linj}(E,E)$. Conversely, if $Id_{E}\in (\op(\mathsf{A})\circ \Lip_{0})^{\Linj}(E,E)$, item (b) of that Proposition implies that there exist $G\in \mathsf{A}$, a subset $Y\subseteq G$ containing $0$, $g_{2}\in \Lip_{0}(Y,E)$, and $g_{1}\in \Lip_{0}(E,Y)$ such that $Id_{E}=g_{2}\circ g_{1}$. In particular, $g_{1}$ is injective. Denoting by $Z=g_{1}(E)\subseteq Y\subseteq G$, we have that $g_{1}:E\rightarrow Z$ is Lipschitz and bijective. Its inverse $g_{1}^{-1}\colon Z\rightarrow E$ is also Lipschitz. Indeed, given $z_{1}, z_{2}\in Z$, there exist $x_{1}, x_{2}\in E$ such that $z_{i}=g_{1}(x_{i})$, $i=1,2$, and therefore
\begin{align*}
d(g_{1}^{-1}(z_{1}), g_{1}^{-1}(z_{2})) &=d(x_{1}, x_{2})=d(g_{2}\circ g_{1}(x_{1}), g_{2}\circ g_{1}(x_{2}))
\\
&\leq \Lip(g_{2})d(z_{1}, z_{2})
\end{align*}
Hence, $g_{1}\colon E\rightarrow Z$ is a Lipschitz isomorphism, as desired.

\item[b)] Suppose that $f:E\rightarrow Y$ is a Lipschitz isomorphism onto a subset $Y$ of some Banach space $G\in \mathsf{A}$ such that there exists a Lipschitz retraction $r:G\rightarrow Y$. Again, making translations if necessary, we can suppose that $0_{G}\in Y$, $f(0)=0$ and $r(0)=0$. Let $\iota_{Y}^{G}\colon Y \hookrightarrow G$ denote the inclusion. One can verify that
$$
Id_{E}=  (f^{-1}\circ r)\circ Id_{G}\circ(\iota_{Y}^{G}\circ f),
$$
and therefore $Id_E \in \Lip_{0}\circ \op(\mathsf{A})\circ \Lip_{0}(E,E)$. Conversely, if $Id_{E}\in (\Lip_{0}\circ \op(\mathsf{A})\circ \Lip_{0})(E,E)$, then there exist a Banach space $G\in \mathsf{A}$ and functions $f\in \Lip_{0}(E,G)$ and $g\in \Lip_{0}(G,E)$ such that $Id_{E}=g\circ f$. It follows that $f\colon E\rightarrow f(E)$ is a Lipschitz isomorphism and $r=f\circ g\colon G\rightarrow f(E)$ is a Lipschitz retraction.
\end{enumerate}
\end{proof}

Thanks to the well-known Aharoni's theorem \cite{Ah}, every separable Banach space is Lipschitz isomorphic to a subset of $c_{0}$ . Using Proposition \ref{prop: expressing that a banach space is Lipschitz equivalent to a subset}, this can be expressed in terms of Lipschitz ideals.

\begin{prop}
\label{prop: injective hull and zero sequences}
$Id_{E}\in (\op(c_{0})\circ \Lip_{0})^{\Linj}(E,E)$ for any separable Banach space $E$.
\end{prop}

\begin{corollary}
\label{coro: identity of co in Lipo I implies I linj is Lipo}
Let $\I$ be a Banach Lipschitz ideal such that $Id_{c_{0}}\in \Lip_{0}\circ \I(c_{0},c_{0})$. Then $Id_{E}\in \I^{\Linj}(E,E)$ for any separable Banach space $E$.
\end{corollary}

\begin{proof}[Proof]
The hypothesis on $\I$ implies that $\Lip_{0}\circ \op(c_{0})\circ \Lip_{0}\subseteq \Lip_{0}\circ \I$. Taking Lipschitz-injective hulls on both sides of this inclusion, and using item (b) of Proposition \ref{prop: several properties of lip inj} together with the previous proposition, we obtain the desired conclusion.
\end{proof}

For example, since $c_{0}$ is a Lipschitz retract of $\ell_{\infty}$ \cite[Example 1.5]{BL}, we have that $Id_{c_{0}}\in \Lip_{0}\circ \op(\ell_{\infty})\circ \Lip_{0}$ by item (b) of Proposition \ref{prop: expressing that a banach space is Lipschitz equivalent to a subset}, so the previous corollary implies that $Id_{E}\in (\op(\ell_{\infty})\circ \Lip_{0})^{\Linj}(E,E)$ for any separable Banach space $E$.

Now we are ready to present an example of a Banach Lipschitz ideal $\I$ such that $\I^{inj}\cap \L$ and $\I^{\Linj}\cap \L$ are different.

\begin{example} 
\label{example: rosenthal counterexample for inj hulls}
Consider the Banach ideal of \textit{Rosenthal operators}, consisting of operators that send bounded sequences to sequences having weakly Cauchy subsequences. By \cite{Alv88}, this ideal coincides isometrically with the injective ideal $\op(\mathsf{N}\ell_1)$, where $\mathsf{N}\ell_{1}$ is the class of Banach spaces that do not contain an isomorphic copy of $\ell_{1}$. Let us consider the composition Lipschitz ideal $\op(\mathsf{N}\ell_{1})\circ \Lip_{0}$, which is injective by virtue of equation \eqref{eq: injective hull of composition ideal}. Since the sequence of canonical vectors $(e_{n})_n$ in $\ell_{1}$ has no weakly Cauchy subsequences, and since the baricenter operator $\beta_{\ell_{1}}\colon \Ae(\ell_{1})\rightarrow \ell_{1}$ sends the sequence $(\delta_{e_{n}})_{n}\subseteq \Ae(\ell_{1})$ to the sequence $(e_{n})_n$, it follows that this is not a Rosenthal operator. Since $\beta_{\ell_1}$ is the linearization of $Id_{\ell_{1}}$, we conclude that $Id_{\ell_1} \notin (\op(\mathsf{N}\ell_{1})\circ \Lip_{0})^{\inj}\cap \L(\ell_1, \ell_1)$. On the other hand, since $c_0$ contains no copies of $\ell_{1}$, we have $Id_{c_{0}}\in \op(\mathsf{N}\ell_{1})\subseteq \Lip_{0}\circ \op(\mathsf{N}\ell_{1})\circ \Lip_{0}$. Applying Corollary \ref{coro: identity of co in Lipo I implies I linj is Lipo}, we obtain in particular that $Id_{\ell_{1}}\in (\op(\mathsf{N}\ell_{1})\circ \Lip_{0})^{\Linj}(\ell_{1},\ell_{1})$. Thus, we obtain the strict inclusion
$$
(\op(\mathsf{N}\ell_{1})\circ \Lip_{0})^{\inj}\cap \L (\ell_1,\ell_1)  \subsetneq 
(\op(\mathsf{N}\ell_{1})\circ \Lip_{0})^{\Linj}\cap \L (\ell_1,\ell_1).
$$
\end{example}

\section{Injective hulls and maximal hull of a Lipschitz ideal}
\label{section maximal}
Following \cite[Section 4]{TV}, given a Banach Lipschitz ideal $\I$, the class of Banach Lipschitz ideals 
\begin{align*}
\left\{\J: \J(X_{0},N)=\I(X_{0},N) \substack{\mbox{ for all finite metric space } X_{0} \mbox{ and } \\  \mbox { finite-dimensional normed space } N }\right\}
\end{align*}
has maximum and minimum. The first one coincides with the maximal hull $\I^{\max}$ introduced in \cite{CPCDJVVV}. The ideal $\I$ is said to be \textit{maximal} if $\I^{\max}=\I$. In \cite{AlTur} it is proved that a Banach Lipschitz ideal $\I$ is maximal if and only if it is regular and \textit{ultrastable}, just as in the case of Banach ideals \cite[Theorem 8.1]{HeiUlt}. For the concept of ultrastability, we need to recall some notions from the theory of ultraproducts of Banach spaces, introduced by Dacunha-Castelle and Krivine \cite{DaCKr}. The definitions and basic results of this theory can be found in Heinrich's work \cite{HeiUlt}.

Let $(X_{i})_{i\in I}$ be a family of metric spaces with base points $0_{i}\in X_{i}$, and let $\ult$ be an ultrafilter on $I$. On the set $\left\{(x_{i})_{i}\in \prod\limits_{i\in I}X_{i}:\sup\limits_{i\in I}d(x_{i},0_{i})<\infty\right\}$ one can define the equivalence relation $(x_{i})_{i}\sim (y_{i})_{i}$ if $\lim\limits_{\ult}d(x_{i},y_{i})=0$. We denote by $(x_{i})_{\ult}$ the equivalence class of an element $(x_{i})_{i}$ in this set. We denote by $(X_{i})_{\ult}$ the set of equivalence classes $(x_{i})_{\ult}$, endowed with the metric $d((x_{i})_{\ult},(y_{i})_{\ult})=\lim\limits_{\ult}d(x_{i},y_{i})$ and with $(0_{i})_{\ult}$ as distinguished point. This metric space is called the \textit{ultralimit} or \textit{ultraproduct} of the family $(X_{i})_{i\in I}$ with respect to the ultrafilter $\ult$. When all the metric spaces $X_{i}$, with $i \in I$, are Banach spaces, their ultraproduct is a Banach space, with norm $\|(x_{i})_{\ult}\|=\lim\limits_{\ult}\|x_{i}\|$.

Fix an index set $I$, families of metric spaces $(X_{i})_{i\in I}$, $(Y_{i})_{i\in I}$, and let $\ult$ be an ultrafilter on $I$. Given a family of Lipschitz maps $f_{i} \in \Lip_0(X_{i},Y_{i})$ indexed by $I$ such that $\sup\limits_{i\in I}\Lip(f_{i})<\infty$, the function $(f_{i})^{\ult}\colon (X_{i})_{\ult}\rightarrow (Y_{i})_{\ult}$ given by
\begin{align*}
(f_{i})^{\ult}((x_{i})_{\ult}):=(f_{i}x_{i})_{\ult}
\end{align*}
maps $0$ to $0$ and is Lipschitz with norm $\Lip((f_{i})^{\ult})\leq \lim\limits_{\ult}\Lip(f_{i})$. If the functions $f_{i}$, $i \in I$, are linear operators between Banach spaces, then $(f_{i})^{\ult}$ is a linear operator.

Given families of metric spaces $(X_i)_{i \in I}, (Y_i)_{i \in I}, (Z_i)_{i \in I}$ and Lipschitz maps $f_i \in \Lip_0(X_i, Y_i)$ and $g_i \in \Lip_0(Y_i,Z_i)$, $i \in I$, such that $\sup_{i \in I} \Lip(f_i)$ and $\sup_{i\in I} \Lip(g_i)$ are finite, we have
$$
(g_{i}\circ f_{i})^{\ult}=(g_{i})^{\ult}\circ (f_{i})^{\ult}.
$$

Following the definition of ultrastable Banach ideal \cite[Definition 8.8.5]{Pie}, the corresponding notion for Banach Lipschitz ideals was introduced in \cite{AlTur}. A Banach Lipschitz ideal $\I$ is said to be \textit{ultrastable} if for every family of Lipschitz operators $(f_{i})_{i\in I}\subseteq \I$ with $\sup\limits_{i\in I}\|f_{i}\|_{\I}<\infty$ and for every ultrafilter $\ult$ on $I$, the ultraproduct $(f_{i})^{\ult}$ belongs to $\I$ with $\|(f_{i})^{\ult}\|_{\I}\leq \lim\limits_{\ult}\|f_{i}\|_{\I}$. As we mentioned at the beginning of this section, a Banach Lipschitz ideal $\I$ is maximal if and only if it is regular and ultrastable \cite[Theorem 3.6]{AlTur}. Moreover, from the proof that regularity together with ultrastability imply maximality, it follows that if $\I$ is an ultrastable Banach Lipschitz ideal, then $\I^{\reg}=\I^{\max}$ \cite[Remark 3.7]{AlTur}, and in particular ultrastability is preserved under taking the regular hull. Let us now see that it is also preserved under taking the injective hull or the Lipschitz injective hull. Before that, note that given families of metric spaces $(X_i)_{i \in I}$, $(Y_i)_{i \in I}$ and isometries $J_{i}\colon X_{i}\rightarrow Y_{i}$, $i \in I$, taking an ultrafilter $\ult$ on $I$ we have that $(J_{i})^{\ult}\colon (X_{i})_{\ult}\rightarrow (Y_{i})_{\ult}$ is an isometry. Indeed, given $(x_{i})_{\ult}, (y_{i})_{\ult}\in (X_{i})_{\ult}$, we have
$$
d((J_{i})^{\ult}((x_{i})_{\ult}), (J_{i})^{\ult}((y_{i})_{\ult}))=\lim\limits_{\ult}d(J_{i}x_{i}, J_{i}y_{i})=\lim\limits_{\ult}d(x_{i},y_{i})=d((x_{i})_{\ult}, (y_{i})_{\ult}).
$$

\begin{prop}
\label{prop: injective hulls of ultrastable is ultrastable}
Let $\I$ be an ultrastable Banach Lipschitz ideal. Then $\I^{\inj}$ and $\I^{\Linj}$ are ultrastable. 
\end{prop}

\begin{proof}[Proof]
Take families of metric spaces $(X_i)_{i \in I}$, Banach spaces $(E_i)_{i \in I}$ and Lipschitz operators $(f_i\colon X_{i}\rightarrow E_{i})_{i\in I}$. Suppose that $f_i\in \I^{\inj}(X_i, E_i)$ for each $i \in I$ and $\sup\limits_{i\in I}\|f_{i}\|_{\I^{\inj}}<\infty$, equivalently, $\sup\limits_{i\in I}\|J_{E_{i}}\circ f_{i}\|_{\I}<\infty$. Let $\ult$ be an ultrafilter on $I$. Since in particular we have $\sup\limits_{i\in I}\Lip(f_{i})<\infty$, the ultraproduct $(f_{i})^{\ult}\colon (X_{i})_{\ult}\rightarrow (E_{i})_{\ult}$ is well defined. Since $J_{E_{i}}$ is a linear isometry for every $i\in I$, the ultraproduct $(J_{E_{i}})^{\ult}\colon (E_{i})_{\ult}\rightarrow (\ell_{\infty}(B_{E_{i}'}))_{\ult}$ is a linear isometry. Since by hypothesis $\I$ is ultrastable, the Lipschitz operator $(J_{E_{i}}\circ f_{i})^{\ult}=(J_{E_{i}})^{\ult}\circ (f_{i})^{\ult}$ belongs to $\I((X_{i})_{\ult}, (\ell_{\infty}(B_{E_{i}'}))_{\ult})$ with $\|(J_{E_{i}})^{\ult}\circ (f_{i})^{\ult}\|_{\I}\leq \lim_{\ult} \|J_{E_{i}}\circ f_{i}\|_{\I}=\lim_{\ult}\|f_{i}\|_{\I^{\inj}}$. By item (a) of Proposition \ref{prop: injectivity characterization in terms of linear isometries}, we have $(f_{i})^{\ult}\in \I^{\inj}((X_{i})_{\ult}, (E_{i})_{\ult})$ with $\|(f_{i})^{\ult}\|_{\I^{\inj}}\leq \|(J_{E_{i}})^{\ult}\circ (f_{i})^{\ult}\|_{\I}\leq \lim_{\ult}\|f_{i}\|_{\I^{\inj}}$. 

Now suppose that $f_{i}\in\I^{\Linj}(X_i,E_i)$ for each $i \in I$ and $\sup\limits_{i\in I}\|f_{i}\|_{\I^{\Linj}}$ is finite. As before, the ultraproduct $(f_{i})^{\ult}\colon (X_{i})_{\ult}\rightarrow (E_{i})_{\ult}$ is well defined. Let $\varepsilon>0$. For each $i\in I$, let $g_{i}\in \I(X_{i},F_{i})$ dominate $f_{i}$ and satisfy $\|g_{i}\|_{\I}\leq \|f_{i}\|_{\I^{\Linj}}+\varepsilon$. Then $\sup\limits_{i\in I}\|g_{i}\|_{\I}<\infty$, so since $\I$ is ultrastable, $(g_{i})^{\ult}\in \I((X_{i})_{\ult}, (F_{i})_{\ult})$ with $\|(g_{i})^{\ult}\|_{\I}\leq \lim\limits_{\ult}\|g_{i}\|_{\I}\leq \varepsilon+\lim_{\ult}\|f_{i}\|_{\I^{\Linj}}$. Since $(g_{i})^{\ult}$ dominates $(f_{i})^{\ult}$, this proves that $(f_{i})^{\ult}\in \I^{\Linj}((X_{i})_{\ult},(E_{i})_{\ult})$ and $\|(f_{i})^{\ult}\|_{\I^{\Linj}}\leq \varepsilon+\lim_{\ult}\|f_{i}\|_{\I^{\Linj}}$, and since $\varepsilon>0$ is arbitrary, $\|(f_{i})^{\ult}\|_{\I^{\Linj}}\leq \lim_{\ult}\|f_{i}\|_{\I^{\Linj}}$.
\end{proof}

Since every injective or Lipschitz-injective Lipschitz ideal is regular, from the previous proposition we deduce the following.

\begin{corollary}
\label{coro: injectuve hulls of ultrastable}
If $\I$ is an ultrastable Banach Lipschitz ideal, then $\I^{\inj}$ and $\I^{\Linj}$ are maximal.
\end{corollary}

In particular, if $\I$ is a maximal Banach Lipschitz ideal, then $\I^{\inj}$ and $\I^{\Linj}$ are maximal. Moreover, we have

\begin{prop}
For any Banach Lipschitz ideal $\I$,
$$ (\I^{\inj})^{\max}=(\I^{\max} )^{\inj}\quad \text{ and }\quad (\I^{\Linj})^{\max}=(\I^{\max})^{\Linj}.$$
\end{prop}

\begin{proof}
In each of the equalities we want to prove, both sides are maximal Banach Lipschitz ideals, so it suffices to see that for any finite metric space $X_{0}$ and finite-dimensional Banach space $N$, we have
$$
\I^{\inj}(X_{0},N)= (\I^{\max})^{\inj}(X_{0},N)\quad \text{ and }\quad \I^{Linj}(X_{0},N)= (\I^{\max})^{\Linj}(X_{0},N).
$$
(here, the equalities just mean the equalities of the corresponding norms, since any Lipschitz operator from a finite metric space belongs to any Lipschitz ideal).
Since $\I\subseteq \I^{\max}$, taking injective and Lipschitz-injective hulls at both sides, we get respectively
$$
\I^{\inj}\subseteq (\I^{\max})^{\inj} \quad \text{ and }\quad \I^{\Linj}\subseteq (\I^{\max})^{\Linj}.
$$ Therefore, we only have to check that
$$
(\I^{\max})^{\inj}(X_{0},N)\subseteq \I^{\inj}(X_{0},N) \quad \text{ and } \quad (\I^{\max})^{\Linj}(X_{0},N)\subseteq \I^{\Linj}(X_{0},N).
$$ Suppose that $f\in (\I^{\max})^{\inj}(X_{0},N)$. Then $J_{N}\circ f\in \I^{\max}(X_{0},\ell_{\infty}(B_{N'}))$ with $$\|J_{N}\circ f\|_{\I^{\max}}= \|f\|_{(\I^{\max})^{\inj}}.$$ Since $J_{N}(N)$ is a finite-dimensional subspace of $\ell_{\infty}(B_{N'})$, by local properties of $L_{\infty}$-spaces, given $\varepsilon>0$, there is a linear embedding $T\colon J_{N}(N)\rightarrow \ell_{\infty}^{n}$ such that $\|T\|=1$ and $\|T^{-1}\|\leq 1+\varepsilon$ for some $n\in \mathbb{N}$, where $T^{-1}$ is an abuse of notation for the inverse map of the correstriction of $T$ to its image. Let $\widetilde{J}_{N}\colon N\rightarrow J_{N}(N)$ be the correstriction of $J_{N}$ to its image. By the $1$-injectivity of $\ell_{\infty}^{n}$, there exists $\widetilde{T}\in \L(\ell_{\infty}(B_{N'}), \ell_{\infty}^{n})$ such that $\widetilde{T}\circ J_{N}=T\circ \widetilde{J}_{N}$ and $\|\widetilde{T}\|=\|T\|=1$. Since $T\circ \widetilde{J}_{N}\circ f$ is a Lipschitz operator from a finite metric space to a finite-dimensional Banach space, $\|T\circ \widetilde{J}_{N}\circ f\|_{\I}=\|T\circ \widetilde{J}_{N}\circ f\|_{\I^{\max}}$. Denoting by $\iota_{J_{N}(N)}\colon J_{N}(N)\rightarrow \ell_{\infty}(B_{N'})$ the inclusion, we have
\begin{align*}
\|f\|_{\I^{\inj}} &=\|J_{N}\circ f\|_{\I}= \|\iota_{J_{N}(N)}\circ T^{-1}\circ T\circ \widetilde{J_{N}}\circ f\|_{\I}\leq (1+\varepsilon)\|T\circ \widetilde{J_{N}}\circ f\|_{\I^{\max}}
\\
&=(1+\varepsilon)\|\widetilde{T}\circ J_{N}\circ f\|_{\I^{\max}}\leq (1+\varepsilon)\|J_{N}\circ f\|_{\I^{\max}}=(1+\varepsilon)\|f\|_{(\I^{\max})^{\inj}}.
\end{align*}
Being $\varepsilon>0$ arbitrary, we have $\|f\|_{\I^{\inj}}\leq \|f\|_{(\I^{\max})^{\inj}}$, as desired.

Now it remains to prove that $$(\I^{\max})^{\Linj}(X_{0},N)\subseteq \I^{\Linj}(X_{0},N).$$

Take $f\in (\I^{\max})^{\Linj}(X_{0},E_{0})=((\I^{\max})^{\inj})^{\Linj}(X_{0},N)$ and $\varepsilon>0$ (the equality is due to item (c) of Proposition \ref{prop: several properties of lip inj}). By definition, there are a Banach space $F$ y $g\in (\I^{\max})^{\inj}(X_{0},F)$ that dominates $f$ and $\|g\|_{(\I^{\max})^{\inj}}\leq \|f\|_{(\I^{\max})^{\Linj}}+\varepsilon$. By the injectivity of $(\I^{\max})^{\inj}$, we can assume, thanks to Proposition \ref{prop: injectivity characterization in terms of linear isometries}, that $F$ is finite-dimensional (replacing it by $\text{span}(g(X_{0}))$ if necessary). Since we have already proved that $(\I^{\max})^{\inj}=(\I^{\inj})^{\max}$ and $g$ is a Lipschitz operator from a finite metric space to a finite-dimensional Banach space, we have $\|g\|_{(\I^{\max})^{\inj}}=\|g\|_{(\I^{\inj})^{\max}}=\|g\|_{\I^{\inj}}$. So $g$ dominates $f$ and $\|g\|_{\I^{\inj}}\leq \|f\|_{(\I^{\max})^{\Linj}}+\varepsilon$. Therefore 
$$
\|f\|_{\I^{\Linj}}=\|f\|_{(\I^{\inj})^{\Linj}}\leq \|g\|_{\I^{\inj}}\leq \|f\|_{(\I^{\max})^{\Linj}}+\varepsilon
.$$ 
Since $\varepsilon>0$ is arbitrary, we have $\|f\|_{\I^{\Linj}}\leq \|f\|_{(\I^{\max})^{\Linj}}
$, which completes the proof.

\end{proof}

Given $1\leq p<\infty$, it is known that the ideals $\Pi_{p}^{L}$ and $(\text{op}(\mathsf{L}_{p})\circ \Lip_{0})^{\Linj}$, described in Examples \ref{example: lipschitz p summing operators} and \ref{example: lipschitz p factorable of chavez dominguez}, are maximal (this follows, for example, by applying \cite[Theorem 2.6, Theorem 2.8]{CPCDJVVV17} in combination with \cite[Corollary 5.2]{CPCDJVVV}). Since by \cite[Theorem 3.3]{HeiUlt} the Banach ideals $\mathcal{PI}_{p}$ and $\text{op}(\mathsf{L}_{p})$ are ultrastable, and the composition Lipschitz ideal generated by an ultrastable Banach ideal is ultrastable \cite[Proposition 3.2]{AlTur}, applying Corollary \ref{coro: injectuve hulls of ultrastable} we obtain another proof that $\Pi_{p}^{L}$ and $(\text{op}(\mathsf{L}_{p})\circ \Lip_{0})^{\Linj}$ are maximal.

${}$\\
\noindent\textbf{Funding Information. } This work was partially supported by a doctoral fellowship with the Consejo Nacional de Investigaciones Cient\'{\i}ficas y T\'ecnicas (CONICET).

\end{document}